\documentclass[11pt,a4paper]{amsart}
\usepackage[margin=23mm,headheight=14pt,headsep=13pt]{geometry}
\usepackage[T1]{fontenc}
\usepackage{lmodern,amsmath,amssymb,amsthm,microtype,xcolor}
\definecolor{ink}{RGB}{22,65,101}
\usepackage[colorlinks,allcolors=ink,pdftitle={Harmonic representatives of every Hopf class},pdfauthor={Xiong SiWei}]{hyperref}
\numberwithin{equation}{section}
\newtheorem{theorem}{Theorem}[section]
\newtheorem*{historical}{Conjecture}
\newtheorem*{eellssampson}{Eells--Sampson theorem}
\newtheorem{proposition}[theorem]{Proposition}
\newtheorem{lemma}[theorem]{Lemma}
\theoremstyle{definition}
\newtheorem{definition}{Definition}
\theoremstyle{plain}
\newtheorem*{regularity}{Partial regularity theorem}
\title{Harmonic representatives of every Hopf class}
\author{Xiong SiWei}
\address[Xiong SiWei]{Qiuzhen College, Tsinghua University, Beijing, People's Republic of China}
\date{}

\begin{document}
\begin{abstract}
We prove that every homotopy class of maps from the round three-sphere to the round
two-sphere contains a smooth harmonic map. For each positive integer \(q\), we exhibit symmetries that force every continuous equivariant map to have Hopf invariant \(q\). We then minimize the Dirichlet energy in the corresponding equivariant class and establish smoothness by Béthuel's partial regularity theorem.
\end{abstract}
\maketitle

\section{Introduction}

A smooth map $u:M\to N$ between Riemannian manifolds, with $M$ closed,
is \emph{harmonic} if it is a critical point of the Dirichlet energy
\begin{equation}\label{energy}
 E(u)=\frac{1}{2}\int_M |du|^2\,dV_M.
\end{equation}
For the unit sphere $N=S^n\subset\mathbb R^{n+1}$, this is equivalent to
\[
 -\Delta u=|du|^2u,\qquad \Delta=\operatorname{div}\nabla.
\]

\begin{eellssampson}[\cite{ES},1964]
If $M,N$ are closed and $N$ has nonpositive sectional curvature, every
homotopy class of maps $M\to N$ contains a smooth energy-minimizing
harmonic representative.
\end{eellssampson}

\subsection{Harmonic representatives of sphere classes}
For round spheres, Yau (\cite[p.~695]{Yau}, 1982) asked whether the following holds.

\begin{historical}[Yau, Problem~112]
Every element of $\pi_i(S^n)$ admits a smooth harmonic representative
$S^i\to S^n$ for the standard round metrics, for all $i,n\ge1$.
\end{historical}

Yau also posed the question for compact targets with finite fundamental
group. Ratto (\cite{Ratto89},1989) studied deformations of the domain metric.

Smith (\cite{Smith},1975) constructed harmonic self-maps of spheres of
every degree in dimensions at most seven, and Peng and Tang
(\cite{PT},1997) constructed such maps of degree two in further families
of odd dimensions.

Gastel (\cite{Gastel},2002) obtained harmonic representatives of the
nonzero classes in
\[
 \pi_{n+1}(S^n)\quad(n\ge3),\qquad
 \pi_{n+2}(S^n)\quad(n\ge5\text{ odd}),
\]
and of infinitely many classes in $\pi_n(S^n)$ for each $n\ge1$.

Fu, Hong and Wang (\cite{FHW},2026) proved every degree
in every dimension for $\pi_n(S^n)$.

\subsection{The Hopf invariant and the conjectures of Eells and Ding}
We identify $\pi_3(S^2)$ with $\mathbb Z$ by the Hopf invariant, normalized by the Hopf fibration
\begin{equation}\label{hopf}
 \eta(z,w)=(2z\bar w,|z|^2-|w|^2),\qquad H(\eta)=1.
\end{equation}
Ratto (\cite{Ratto88},1988) obtained a harmonic representative of every
class by varying the domain metric. Eells and Ferreira (\cite{EF},1991) showed that a conformal change
suffices. We henceforth fix both round metrics.

For an isometry $I$ of $S^3$ and a holomorphic or antiholomorphic map
$F:S^2\to S^2$, the composition $F\circ\eta\circ I$ is harmonic with
\begin{equation}\label{square}
 H(F\circ\eta\circ I)=\deg(I)(\deg F)^2.
\end{equation}
Baird and Wood (\cite{BW},1988) classified all nonconstant harmonic
morphisms $S^3\to S^2$ as such compositions. The Hopf construction
with nonzero weights $k,l$ has invariant $kl$ and admits a harmonic
profile exactly when $|k|=|l|$, as shown by Eells and Ratto (\cite{ER},1990).

Wang (\cite[p.~730]{Wang},2000) recorded the following conjectures.
We quote \cite[Conjectures~1.1 and~1.2]{HPSS}, with $\pi=\eta$.

\begin{historical}[Eells]
Every harmonic map $u:S^3\to S^2$ has the form $u=R\circ\pi\circ A$
for a weakly conformal map $R:S^2\to S^2$ and an isometry $A:S^3\to S^3$.
\end{historical}

\begin{historical}[Ding]
A homotopy class of maps $S^3\to S^2$ contains a harmonic map if and
only if its (absolute) Hopf invariant is $k^2$ for some integer $k$.
\end{historical}

By \eqref{square}, Eells' conjecture implies Ding's.
Wang (\cite{Wang},2000) proved the signed-square criterion for
circle-invariant harmonic maps. Rivi\`ere (\cite{Riv},2023) proved the factorization
for nonconstant harmonic maps of Morse index at most four. Chen, Wang and
Zhang (\cite{CWZ},2026) showed that the index-four maps are precisely the compositions in
\eqref{square} with $|\deg F|=1$. Georgakopoulos, Magliaro, Mari and Savas-Halilaj
(\cite{GMMS},2025) proved rigidity under bounds on the Hessian and
singular values.

Hirst, Platt, S\'a Earp and Stein (\cite[Theorem~1.1]{HPSS},2026)
constructed harmonic maps with $|H|=2,3,4,5,6$, disproving both conjectures.
Guo, Magliaro, Mari and Savas-Halilaj (\cite{Guo},2026) constructed
a harmonic map with $H\in\{0,\pm6\}$ that does not factor through
a Hopf fibration.

\subsection{Main result}
We resolve the case $(i,n)=(3,2)$ of Yau's Problem~112 and thereby obtain
an analytic disproof of the conjectures of Eells and Ding.

\begin{theorem}\label{main}
For every integer $h$ there exists a smooth harmonic map $u:S^3\to S^2$
between the unit round spheres with $H(u)=h$.
\end{theorem}

\subsection{Outline of the proof.}
For \(q\ge1\), the symmetries defined in Section 2 force every continuous equivariant map to have Hopf invariant \(q\). An equivariant energy minimizer is stationary harmonic (Proposition~\ref{min}) 
and smooth by B\'ethuel's theorem (\cite[Theorem~I.1]{Bethuel}, 1993), since any singular
orbit would have positive length. An orientation-reversing isometry of
the domain gives $-q$, and constant maps give zero.

\section{Equivariance and the Hopf invariant}
\begin{definition}
Writing $\mathbb H$ for the quaternions, we identify
\[
 S^3=\{x\in\mathbb H:|x|=1\},\qquad
 S^2=\{a\in\operatorname{Im}\mathbb H:|a|=1\}.
\]
Under these identifications, the Hopf fibration \eqref{hopf} takes the form
\[
 \eta(x)=xi\bar{x}.
\]
Fix an integer $q\ge1$. Write $x=x_++x_-$ in the orthogonal decomposition
$\mathbb H=\mathbb C\oplus\mathbb C^\perp$, where $x_\pm=\tfrac12(x\mp ixi)$
satisfy $ix_\pm=\pm x_\pm i$.
Let $G=S^1\times(\mathbb Z/2\mathbb Z)$ act on $x\in S^3$ and $a\in S^2$ by
\begin{equation}\label{actions}
\begin{aligned}
 g_tx&=e^{it}x_++e^{iqt}x_-, & \iota x&=x_+-x_-=-ixi,\\
 \rho(g_t)a&=e^{iqt}ae^{-iqt}, & \rho(\iota)a&=iai.
\end{aligned}
\end{equation}
For $g\in G$ and $u\in W^{1,2}(S^3,\mathbb R^3)$, set
\[
 (T_gu)(x)=\rho(g)^{-1}u(gx).
\]
The equivariant class is
\begin{equation}\label{admissible}
 \mathcal A=
 \left\{u\in W^{1,2}(S^3,\mathbb R^3)\ \middle|\
 \begin{aligned}
   &|u|=1\quad\text{a.e.},\\
   &T_gu=u\quad\text{in }L^2\text{ for every }g\in G
 \end{aligned}
 \right\}.
\end{equation}
\end{definition}
For $q>1$, the actions in \eqref{actions} are orthogonally equivalent to
the restrictions to $G$ of the actions in \cite[(2.1)]{HPSS}.

\newpage
\begin{lemma}\label{frame}
$\mathcal A$ contains a smooth map.
\end{lemma}
\begin{proof}
Since $x_+^q\perp x_-$, the map
\[
 Q:S^3\to S^3,\qquad Q(x)=\frac{x_+^q+x_-}{|x_+^q+x_-|}
\]
is smooth. By \eqref{actions},
\[
 Q(g_tx)=e^{iqt}Q(x),\qquad Q(\iota x)=-iQ(x)i.
\]
Choose any $E\in S^2$ with $Ei=-iE$. Then $u_*(x)=Q(x)E\overline{Q(x)}$
satisfies $u_*(gx)=\rho(g)u_*(x)$ for all $g\in G$. Hence $u_*\in\mathcal A$.
\end{proof}
\begin{proposition}\label{class}
Every continuous representative $u$ of a map in $\mathcal A$ satisfies $H(u)=q$.
\end{proposition}
\begin{proof}
By continuity, $|u(x)|=1$ and $u(gx)=\rho(g)u(x)$ for every $x\in S^3$
and $g\in G$. Writing $Q=Q(x)$ as in Lemma~\ref{frame}, set
\[
 p(x)=\overline{Q} iQ,\qquad v(x)=\overline{Q} u(x)Q.
\]
The fibers of $x\mapsto x_+^q+x_-$ are precisely the orbits of
$\langle g_{2\pi/q}\rangle$. Its image is the set
\[
 \{b\in\mathbb H:|b_+|^{2/q}+|b_-|^2=1\}.
\]
Since this set meets each ray from the origin exactly once, radial
projection shows that $Q$ induces a homeomorphism
$S^3/\langle g_{2\pi/q}\rangle\cong S^3$.
Since $Q(g_tx)=e^{iqt}Q(x)$ and $x\mapsto\bar x ix$
is the Hopf projection for left multiplication by $S^1$,
$p$ induces a homeomorphism $S^3/S^1\cong S^2$.

Moreover,
\[
\begin{aligned}
 p(g_tx)&=p(x), & p(\iota x)&=-ip(x)i,\\
 v(g_tx)&=v(x), & v(\iota x)&=iv(x)i.
\end{aligned}
\]
Hence $v=f\circ p$ for some continuous $f:S^2\to S^2$
satisfying
\[
 f(-iyi)=if(y)i.
\]
Since $y\mapsto-iyi$ is a rotation and $y\mapsto iyi$ is a reflection,
\[
 \deg f=\deg(y\mapsto f(-iyi))
 =\deg(y\mapsto if(y)i)=-\deg f.
\]
Thus $\deg f=0$, so $f$ is homotopic to the constant map with value $i$
\cite[Corollary~4.25]{Hatcher}. Substituting this homotopy into
$u(x)=Qf(p(x))\overline{Q}$ gives
\[
 u\simeq\eta\circ Q.
\]
The Hopf fibration induces an isomorphism
$\eta_*:\pi_3(S^3)\to\pi_3(S^2)$ since $\pi_2(S^1)=\pi_3(S^1)=0$
\cite[Example~4.51]{Hatcher}. Hence $H(u)=\deg Q$ by \eqref{hopf}.
At each of the $q$ preimages $x\in\mathbb C$ of $1$, given by $x^q=1$,
\[
 dQ_x(itx+b)=iqt+b\qquad(t\in\mathbb R,\ b\in\mathbb C^\perp).
\]
Choose $b_1,b_2\in\mathbb C^\perp$ so that $(i,b_1,b_2)$ is a positively oriented
orthonormal basis of $T_1S^3$. Then $(ix,b_1,b_2)$ is positively oriented at $x$,
and in these bases $dQ_x$ has matrix $\operatorname{diag}(q,1,1)$.
Hence each local degree is $+1$, and $H(u)=q$.
\end{proof}

\section{Equivariant minimization and regularity}

\begin{proposition}\label{min}
The energy $E$ defined in \eqref{energy} attains its minimum on
$\mathcal A$. Every minimizer is weakly harmonic
and stationary under domain variations.
\end{proposition}
\begin{proof}
By Lemma~\ref{frame}, choose $(u_j)\subset\mathcal A$ with
$E(u_j)\to\inf_{\mathcal A}E<\infty$. Since
$\|u_j\|_{W^{1,2}}^2=\operatorname{Vol}(S^3)+2E(u_j)$, Rellich compactness
and weak compactness give
\[
 \exists \text{ a subsequence }u_j\rightharpoonup u\text{ in }W^{1,2},\qquad
 u_j\to u\text{ in }L^2\text{ and a.e.}
\]
So $|u|=1$ a.e. and, for every $g\in G$,
\[
 \|T_gu-u\|_2\le\|T_g(u-u_j)\|_2+\|u_j-u\|_2=2\|u_j-u\|_2\to0.
\]
So $u\in\mathcal A$ and $E(u)\le\liminf_j E(u_j)=\inf_{\mathcal A}E$.

\smallskip\noindent\emph{Weak harmonicity.}
For $\phi\in C^\infty(S^3,\mathbb R^3)$ and normalized Haar measure $dg$, set
\[
 \bar\phi=\int_G T_g\phi\,dg,\qquad
 u_t=\frac{u+t\bar\phi}{|u+t\bar\phi|},\qquad |t|\|\bar\phi\|_\infty<\frac12.
\]
Since $T_g\bar\phi=\bar\phi$, we have $u_t\in\mathcal A$. The Sobolev chain rule gives
\[
 \dot u_0=\bar\phi-(u\cdot\bar\phi)u,\qquad u\cdot du=0.
\]
Define
\[
 L_u(\phi)=\int_{S^3}\bigl(\langle du,d\phi\rangle-|du|^2u\cdot\phi\bigr)\,dV.
\]
Since $u\circ g=\rho(g)u$ and both actions are isometric,
$L_u(T_g\phi)=L_u(\phi)$. Hence, by minimality,
\[
 L_u(\phi)=\int_G L_u(T_g\phi)\,dg=L_u(\bar\phi)=\left.\frac{d}{dt}E(u_t)\right|_0=0.\quad \forall \phi\in C^\infty(S^3,\mathbb R^3)
\]
Thus
\begin{equation}\label{weak}
 -\Delta u=|du|^2u\qquad\text{in }\mathcal D'(S^3,\mathbb R^3).
\end{equation}

\smallskip\noindent\emph{Stationary under domain variations.}
Let $\Phi_t^Y$ be the flow of a smooth field $Y$ on $S^3$.
By the standard first variation formula for the
Dirichlet energy under domain variations
(see \cite[Sections~1.3.2 and~1.4.4]{Helein}), we have
\[
 D_u(Y):=\left.\frac{d}{dt}E(u\circ\Phi_t^Y)\right|_0
 =\int_{S^3}\left(\langle du\otimes du,\nabla Y\rangle
 -\frac12|du|^2\operatorname{div}Y\right)dV .
\]
Only smooth metric and volume factors are differentiated against $L^1$ tensors.
For $\bar Y=\int_G g_*Y\,dg$,
\[
 g_*\bar Y=\bar Y
 \ \Longrightarrow\ g\circ\Phi_t^{\bar Y}=\Phi_t^{\bar Y}\circ g
 \ \Longrightarrow\ u\circ\Phi_t^{\bar Y}\in\mathcal A .
\]
Since $u\circ g=\rho(g)u$ and $\rho(g)$ is orthogonal,
\[
 g^*(du\otimes du)=d(u\circ g)\otimes d(u\circ g)=du\otimes du
 \qquad\text{a.e.}
\]
Thus, by invariance and minimality,
\[
 D_u(Y)=\int_G D_u(g_*Y)\,dg=D_u(\bar Y)=0.
\]

\end{proof}

\begin{regularity}[{B\'ethuel~\cite[Theorem~I.1]{Bethuel}}]
Let $M,N$ be closed Riemannian manifolds with $\dim M=m\ge3$.
If $u\in W^{1,2}(M,N)$ is weakly harmonic and stationary under domain
variations, its singular set has zero $\mathcal H^{m-2}$ (Hausdorff) measure.
\end{regularity}

\begin{proof}[Proof of Theorem~\ref{main}]
For $q\ge1$, let $u\in\mathcal A$ be a minimizer given by
Proposition~\ref{min}. B\'ethuel's theorem with $m=3$ gives
\[
 S=\{x:u\text{ has no smooth local representative near }x\},\qquad \mathcal H^1(S)=0.
\]
Equivariance transports smooth local representatives, so $gS=S$. Moreover,
\[
 \left|\left.\frac{d}{dt}g_tx\right|_{t=0}\right|^2
 =|x_+|^2+q^2|x_-|^2\ge1.
\]
Thus every $S^1$-orbit has positive length. If $x\in S$, then $S^1x\subset S$ with positive $\mathcal H^1$ measure, contradicting $\mathcal H^1(S)=0$.

Hence $S=\varnothing$. The local representatives agree on overlaps by continuity.
The resulting smooth map is equivariant by continuity and harmonic by
\eqref{weak}. Proposition~\ref{class} gives $H(u)=q$.

To obtain Hopf invariant $-q$, precompose $u$ with quaternionic conjugation
$x\mapsto\bar x$, an isometry of degree $-1$. A constant map is harmonic
and has Hopf invariant zero.
\end{proof}

\section*{AI Usage Statement}
I used OpenAI's GPT 6 Astra and Codex to explore proof strategies,
review mathematical arguments, identify relevant articles. I take full responsibility for the content
of this paper.

\end{document}